\documentclass[11pt]{amsart}
\usepackage[inline]{asymptote}
\usepackage{amsmath}
\usepackage{amssymb}
\usepackage{amsfonts,epsfig,color}
\usepackage{geometry}
\usepackage{tikz}
\usepackage[d]{esvect}
\usepackage{overarrows}
\usepackage{url}

\newtheorem{theorem}{Theorem}
\newtheorem*{namedtheorem1}{Three Gap Theorem}
\newtheorem*{namedtheorem2}{Original Boshernitzan-Dyson Theorem}
\newtheorem*{namedtheorem3}{Higher-Dimensional Three Gap Theorem (Biringer-Schmidt \cite{BS}, Haynes-Marklof \cite{HM})}
\newtheorem*{namedtheorem4}{Higher-Dimensional Boshernitzan-Dyson Theorem}
\newtheorem*{namedtheorem5}{Uniform Bound on Number of Voronoi Shapes Theorem}
\newtheorem*{namedtheorem6}{Higher-Dimensional Nearest-Neighbor Three Gap Vector Theorem}

\newtheorem{lemma}{Lemma}
\newtheorem{definition}{Definition}
\newtheorem{proposition}{Proposition}
\newtheorem{remark}{Remark}
\newtheorem{corollary}{Corollary}

\begin{document}

\title{Gap Vectors on the $m$-dimensional Torus and the Boshernitzan-Dyson Theorem}
\author{Hrishabh Bhowmik}
\address{Carmel High School\\
  Carmel, IN 46033\\
  USA}
\email{hrishabhbhowmik@gmail.com}

\author{Roland Roeder}
\address{IU Indianapolis Department of Mathematics\\
         402 North Blackford Street room LD270\\
         Indianapolis, Indiana 46202-3267 \\
         USA}
\email{roederr@iu.edu}
\date{\today}
\maketitle

\begin{abstract}
We consider the values of a system of $m$ linear forms in $n$ variables, modulo $1$, as elements of the $m$-dimensional torus. When evaluated on all integer vectors inside a convex region containing the origin in its interior, we obtain a finite subset of the torus. We consider how this set changes when we dilate the region by values of $T>0$ tending to $\infty$. When the system of linear forms is Badly Approximable, we prove that the number of distinct vectors between nearest neighbor points is bounded independently of $T$. Here and throughout the paper, we use the Euclidean distance on the torus. We prove further results on the Voronoi diagrams associated with these sets. This generalizes a theorem of Boshernitzan and Dyson. Finally, we consider the single-variable case, where the set of points is $\{k\vec\alpha\pmod{1}:1\leq k \leq N\}$ for an arbitrary $\vec\alpha \in \mathbb{R}^m$. Utilizing the space-of-lattices method due to Haynes and Marklof, we show that the number of distinct vectors between nearest neighbor points is at most $4 \cdot 3^m$ for every $N$, which gives an analog of the Higher-Dimensional Three Gap Theorem.
\end{abstract}

\section{Introduction}

This paper is about generalizations of the famous Three Gap Theorem \cite{TG1,TG3,TG2}.
\begin{namedtheorem1}
For any $\alpha \in \mathbb{R}$ and any integer $N \ge 3$, the points $$\{n\alpha \pmod{1} \mid 1 \le n \le N\}$$ partition the unit circle into at most three distinct gap lengths.
\end{namedtheorem1}

One can also consider higher dimensional ``gap lengths." Let $$\vec\alpha=(\alpha_1,\dots,\alpha_m) \in \mathbb{R}^m$$ and consider the finite sets $$S_N(\vec\alpha)=\{k\vec\alpha\pmod{1} : 1 \leq k \leq N\} \in \mathbb{T}^m.$$
\begin{namedtheorem3}
There is a constant $B$ independent of $N$ such that the number of distinct nearest neighbor distances under the Euclidean $2$-norm in $S_N(\vec\alpha) \subseteq \mathbb{T}^m$ is bounded by $B$.
\end{namedtheorem3}

Paper \cite{HM} is devoted to proving explicit bounds on $B$ for each $m$, and in particular, when $m=2$, the bound is $B=5$. The Euclidean $2$-norm is used in \cite{HM}, and we use it throughout this paper as well.
\begin{remark}
    Several people have considered variants of the Higher-Dimensional Three Gap Theorem in which the Euclidean norm is replaced with other norms in \cite{CHEVALLIER, HAYNES_RAMIREZ, MIRONOV_MUSIN}.
\end{remark}

A system of linear forms $\vec{L}$ is comprised of $m$ linear functions $$L_i :\mathbb{R}^{n}\rightarrow \mathbb{R} \text{ where } 1 \leq i \leq m.$$ The following definition will be central to the rest of our paper:
\begin{definition}
A system of $m$ linear forms in $n$ variables  $\vec{L}:\mathbb{Z}^n \rightarrow \mathbb{R}^m$ is {Badly Approximable} in the sense of Schmidt \cite{SCHMIDT} if there exists a constant $C_{BA} > 0$ such that for any non-zero integer vector $\vec{k} \in \mathbb{Z}^n$: $$ ||\vec L(\vec{k})|| \ge \frac{C_{BA}}{|\vec{k}|^{{n/m}}},$$
where $\|\dots\|$ denotes the Euclidean distance from the nearest integer vector and $|\vec{k}|$ denotes the Euclidean norm.
\end{definition}

\begin{remark} Note that Schmidt's original definition uses the maximum norm, but the Euclidean norm is an equivalent choice. Schmidt \cite{SCHMIDT} proved that for any $m$ and $n$, there are uncountably many Badly Approximable systems of $m$ linear forms in $n$ variables. Moreover, for a given choice of $m,n$, Perron \cite{PERRON} provides an explicit way to construct countably many using algebraic number theory. See Section 6 for an example when $m=n=2$.
\end{remark}

In this paper, we use the term region to mean a subset of $\mathbb{R}^n$ which is equal to the closure of its interior. Let $\mathcal R \subset \mathbb{R}^n$ be a {bounded convex region} containing the origin strictly within its interior. We define the search set $M(T)$ as the set of integer vectors in the dilated region:
$$M(T) = (T \cdot \mathcal{R}) \cap \mathbb{Z}^n,$$ where $T>0$ is our search bound.
We consider the set of points on the $m$-dimensional torus defined as \begin{equation*}S_T(\vec L) = \{ \vec{L}(\vec{k}) \pmod{\vec{1}} \mid \vec{k} \in M(T) \} \subseteq \mathbb{T}^m,\end{equation*} where $\mathbb{T}^m$ denotes the $m$-dimensional torus. The original Boshernitzan-Dyson Theorem focused on a single linear form in $n$ variables.
\begin{namedtheorem2}
Let $L$ be a single Badly Approximable linear form in $n$ variables. The number of distinct gap lengths between consecutive points of $S_T(\vec L)$ is bounded by a constant $B$ independent of $T>0$.
\end{namedtheorem2}

For a proof following the methods of Boshernitzan-Dyson, see \cite{BHJRS}. For a proof using homogeneous dynamics and the Dani correspondence, see \cite{HM2}. Here, we generalize these results to a system of $m>1$ linear forms in $n \geq 1$ variables over a convex search region. A gap vector is defined as follows: Let $S$ be a finite set of points on the $m$-dimensional torus $\mathbb{T}^m$.
A gap vector $\vec{v}$ is any vector of the form $\vec{s_j}-\vec{s_i} \pmod 1$ where $\vec{s_i}, \vec{s_j} \in S_T(\vec L)$, $\vec s_j\neq\vec s_i$, and $\vec{s_j}$ is a nearest neighbor of $\vec{s_i}$ with respect to the Euclidean torus distance $\|\cdot\|$ defined below (if there are ties, we allow every nearest neighbor).

\begin{namedtheorem4}
Let $\mathcal{R} \subset \mathbb{R}^n$ be a bounded convex region containing the origin in its interior. Let $\vec{L}: \mathbb{Z}^n \to \mathbb{R}^m$ be a system of $m$ linear forms in $n$ variables that is Badly Approximable in the sense of Schmidt. \\ \indent For any scale factor $T >0$, there exists a constant $B$ independent of $T$ such that the number of distinct nearest neighbor gap vectors in $S_T(\vec L)$, denoted by $D(T)$, satisfies $D(T) \le B$ for all $T$.
\end{namedtheorem4}
We will also prove the following additional statement:
\begin{namedtheorem5}
    Let $\vec{L}$ be a Badly Approximable system of linear forms, and let $\mathcal R \subset \mathbb{R}^n$ be a bounded convex region containing the origin in its interior. There exists a constant $B_{vor} \in \mathbb{N}$ such that for any $T >0$, the number of distinct Voronoi cells, up to translation, determined by the points in $S_T(\vec L) \subseteq \mathbb{T}^m$ is bounded by $B_{vor}$.
\end{namedtheorem5}
\begin{remark}
Since any two norms are comparable up to multiplicative constants, the reader can check from our proofs that both statements above hold for any choice of norm. The only change is the precise values of hte bounds $B$ and $B_{vor}$.
\end{remark}
Our original goal was to prove the two theorems above. However, note that the Higher Dimensional Three Gap Theorem is about distances, rather than gap vectors. 
One may therefore ask if the Higher Dimensional Three Gap Theorem holds for nearest neighbor vectors.
\begin{namedtheorem6} For every $N\geq 2$ and every $\vec\alpha\in\mathbb{R}^m,$ the number of distinct nearest-neighbor gap vectors between nearest neighbor pairs of points of $S_N(\vec{\alpha})$ is bounded by $4 \cdot 3^m$, a constant independent of $N$.
\end{namedtheorem6}
\begin{remark}
In this theorem and in Section 7, gap vectors of $S_{N}(\vec{\alpha })$ are taken as shortest nonzero vectors between pairs of points in the lift $S_{N}(\vec{\alpha })+\mathbb{Z}^{m}\subset \mathbb{R}^{m}$, allowing nonzero integer translations and ties. For example, if $S_N(\vec\alpha)$ consists of a single point, then $(1,0,\dots,0)$ would be a nearest neighbor gap vector.
\end{remark}
We interpret the $m$-dimensional unit torus $\mathbb{T}^{m}$ as the quotient of $\mathbb{R}^{m}$ modulo $\mathbb{Z}^m$: $$\vec{x}=(x_1,\dots,x_m) \sim \vec{y}=(y_1, \dots, y_m) \iff \vec{x}-\vec{y} \in \mathbb{Z}^m.$$ The equivalence class will be denoted by $(x_1, \dots, x_m) \pmod 1$. The quantity 
$$\|\vec{x}-\vec{y}\|=\left(\sum_{i=1}^m\text{dist}(x_i-y_i,\mathbb{Z})^2\right)^\frac{1}{2}=\text{min}_{\ell \in \mathbb{Z}^m}|\vec{x}-\vec{y}-\vec{\ell}|$$
respects this equivalence relation and thus it induces a distance on $\mathbb{T}^{m}$, which we also denote by $\|~ \|$. In other words, if $p, q \in \mathbb{T}^m$, the distance between them is $$\|p - q\| = \|\vec{x}_p - \vec{x}_q\|$$ where $\vec{x}_p, \vec{x}_q \in \mathbb{R}^m$ represent $p$ and $q$. 
\subsection{Related Works}
The reader may find interesting the following papers that are closely related to the three gap theorem \cite{DH,DR,D,T}. Related to the Boshernitzan-Dyson theorem, we recommend \cite{ARNOUX,BK,HM2,HR}. Finally, let us note that gap problems also arise in a variety of contexts, see e.g. \cite{AC,KSW}.

\subsection{Notations}
We consider a system defined by $m$ linear forms in $n$ variables, and assign the following terminologies:
\begin{itemize}
    \item $\vec{L}(\vec{k}) = (L_1(\vec{k}), \dots, L_m(\vec{k}))$.
    \item Given $\vec{v} \in \mathbb{R}^m,$ let $\vec{v} \pmod{\vec{1}}$ denote $(v_1 \pmod{1}, v_2\pmod{1}, \dots v_m \pmod{1}) \in \mathbb{T}^m$.
    \item Given $\vec{p},\vec{q} \in \mathbb{T}^m$, we denote $\vv{pq}=\vec{q}-\vec{p} \pmod{\vec{1}}$.
    \item $|x|$ denotes the Euclidean $2$-norm of a vector or the absolute value of scalar.
    \item $T \cdot \mathcal R$ is the homothetic dilation of the convex region $\mathcal R$ by a scale factor $T$.
    \item $\|\vec{L}(\vec{k})\|$ denotes the Euclidean distance from $\vec L(\vec k)$ to the nearest integer vector: $$\|\vec{L}(\vec{k})\|=\left(\sum_{j=1}^m\|L_j(\vec{k})\|^2\right)^{1/2},$$ where $\|L_j(\vec k)\|$ is the distance from $L_j(\vec k)$ to the nearest integer.
    \item The set of gap vectors:$$G(T) = \{\vec{s_j}-\vec{s_i} \in \mathbb{T}^m \mid \vec{s_i},\vec{s_j} \in S \text{ and } \vec{s_j} \text{ is the nearest neighbor to }\vec{s_i}.\}$$For each $T$, we denote $G(T) = \{\vec{\Delta}_1(T), \dots, \vec{\Delta}_{D(T)}(T)\}$. When $T$ is clear, we drop it from the notation: $\vec{\Delta}_j(T) = \vec{\Delta}_j.$
    \item If $A$ is a finite set, then $|A|$ denotes its cardinality.
    \item $V_m(r)$ denotes the volume of an $m$-dimensional Euclidean ball of radius $r$, where $V_m(r) = V_m(1)r^m$.
    \item $\rho$ is the diameter of $\mathcal R$. Because $\mathcal R$ is bounded, we let $$\rho:=\sup\{|\vec{r_1}-\vec{r_2}| ~ \mid ~\vec{r_1},\vec{r_2} \in \mathcal R\}.$$
    \item $r$ denotes the supremum of the values of $s>0$ such that $|\vec{x}| \leq s \implies \vec{x} \in \mathcal R$.
    \item $B_p(R) \subseteq \mathbb{T}^m$ represents the ball centered at $p$ with radius $R$.
\end{itemize}
\subsection{Structure of the Paper}
Sections 2 to 4 are devoted to proving the Higher Dimensional Boshernitzan-Dyson Theorem. Section 5 is devoted to proving facts about the Voronoi diagrams associated with $S_T(\vec L)$. An explicit example illustrating these results is given in Section 6. We conclude by presenting a proof of the Higher-Dimensional Nearest-Neighbor Three Gap Vector Theorem in Section ~7. 

\subsection{Acknowledgments} The second author thanks Pavel Bleher for introducing him to this subject and for many interesting conversations about it. We are very grateful to Jens Marklof for a proof of the Higher-Dimensional Three Gap Vector Theorem in the special case of $m=2$ that he generated with AI. It was used as a starting point for our proof of that theorem for arbitrary $m \geq 2$. We also thank Alan Haynes, Bogdan Nica, and Anthony Sanchez for their valuable comments.  This work was supported by NSF grant DMS-2154414.

\subsection{AI Disclosure}
As noted in the acknowledgements, AI was used to prototype a proof of the Higher-Dimensional Three Gap Vector Theorem. The remainder of this paper was written without AI, however, we did use AI to check the proofs.

\section{The Lower Bound on Separation Between Vector Sizes in $G(T)$}

For any $T>0$, let $S_{\min}(T) = \min_{i \neq j} \|\vec{\Delta}_i(T) - \vec{\Delta}_j(T)\|$ and assume $M(T) \neq \{0\}$ for the following arguments. Furthermore, $S_{\min}(T)$ is well-defined, as if there was only one gap vector, we would be able to construct a cycle of congruent gap vectors by repeatedly connecting nearest neighbors. This contradicts being Badly Approximable, so there must be at least two gap vectors.

\begin{lemma}
If $\vec{L}$ is Badly Approximable, there is a constant $C_1>0$ such that for all $T >0$, the minimum separation between distinct gap vectors $S_{\min}(T)$ is bounded by $S_{\min}(T) \ge C_1 T^{-n/m}$.
\end{lemma}

\begin{proof}
Let $\vec{\Delta}_i$ and $\vec{\Delta}_j$ be two distinct gap vectors. We can write the length of their difference as $\|\vec{L}(\vec{K})\|$, where $\vec{K} = \vec{k}_i-\vec{k}_j$. Since $\vec{k}_i$ and $\vec{k}_j$ are both differences of pairs of vectors in the dilated region $T \cdot \mathcal R$ and are distinct, their difference $\vec{K}$ must satisfy $0<|\vec{K}| \le 2\rho T$ by our definition of $\rho$. Applying the definition of Badly Approximable gives us:
$$\|\vec{\Delta}_i - \vec{\Delta}_j\|=\|\vec{L}(\vec{K})\| \ge \frac{C_{BA}}{|\vec{K}|^{n/m}} \ge \frac{C_{BA}}{(2\rho T)^{n/m}} = \frac{C_{BA} \cdot (2\rho)^{-n/m}}{T^{n/m}}.$$ 

\noindent Thus, $S_{\min}(T) \ge C_1 T^{-n/m}$ with $C_1 = C_{BA} \cdot (2\rho)^{-n/m}$.
\end{proof}

\section{The Upper Bound on Size of Gap Vectors}
For any $T>0$, let $S_{\max}(T) = \max_j \|\vec{\Delta}_j(T)\|$. \\ \\ The following statement appears as Theorem VI and its Corollary in Chapter 5 of Cassels' book ~\cite{CASSEL}.
\begin{lemma}[Cassels' Transference Theorem]
    Let $\vec{L}$ be a system of $m$ linear forms in $n$ variables. If there are no integer solutions to $||\vec{L}(\vec{x})|| < C
    $ for $0 < |\vec{x}| \le X$ (where $C = \gamma X^{-{n/m}}$), then for any target vector $\vec{\alpha} \in \mathbb{R}^m$, there exists an integer vector $\vec{x}$ with $|\vec{x}| \le X$ such that:
    $$||\vec{L}(\vec{x}) -\vec{\alpha}|| \le \delta X^{-n/m}, $$

    \noindent where $\delta$ only depends on $\gamma$ and the system $\vec{L}$.

\end{lemma}
\begin{remark}
    Theorem VI in Cassels' book is stated with the supremum norm, but the Lemma holds even under the Euclidean norm with $\delta$ dependent on $\gamma,~ L,~m$ and $n$.
\end{remark}

\begin{lemma}

There exists $C_2>0$ such that for all $T > 0$ the maximum gap size satisfies $S_{\max}(T) \le C_2 T^{-n/m}$.

\end{lemma}

\begin{proof}

We begin by setting our search bound to $X = T \cdot r$. By our definition of $r$, any vector $\vec{k}$ satisfying $|\vec{k}| \le T \cdot r$ is contained within the region $T \cdot \mathcal R$. The hypothesis that $\vec{L}$ is Badly Approximable guarantees that for any $0 < |\vec{k}| \le T \cdot r$ we have:

$$ ||\vec{L}(\vec{k})|| \ge \frac{C_{BA}}{|\vec{k}|^{{n/m}}} \ge\frac{C_{BA}}{(T\cdot r)^{{n/m}}}.$$

\noindent We set the constant $C$ in Lemma 2 to be this lower bound: $C = C_{BA}(T \cdot r)^{-n/m}$. This satisfies the hypothesis of Lemma 2 with $\gamma = C_{BA}$, which is independent of $T$.

By Lemma 2, for any target vector $\vec{\alpha}$ on the torus, there exists an integer vector $\vec{x}$ with $|\vec{x}| \le X=T \cdot r$ satisfying:

$$||\vec{L}(\vec{x})-\vec{\alpha}|| \le\delta (T\cdot r)^{-n/m}=\frac{\delta r^{-n/m}}{T^{n/m}}.$$

\noindent Since $0<|\vec{x}| \le T \cdot r$ implies $\vec{x} \in T \cdot \mathcal R$, this vector $\vec{x}$ belongs to our search set $M(T)$. The maximum length of a gap vector $S_{\max}(T)$ is bounded by twice the distance from the most isolated point $\vec{\alpha}$ to our set $S_T(\vec L)$. Therefore:

$$S_{\max}(T) \le\frac{2\delta r^{-n/m}}{T^{n/m}}=C_2 T^{-n/m} $$

\noindent where $C_2 = 2\delta r^{-n/m}$ is independent of $T$.
\end{proof}

\section{Proof of Higher-Dimensional Boshernitzan-Dyson Theorem}

In order to prove the main theorem, we introduce the following lemma:
\begin{lemma}
    Suppose $\mathcal{G}(T) \subseteq \mathbb{T}^m$ is a set of distinct points lying in a Euclidean ball of radius $\alpha T^{-n/m}$ that are pairwise separated by a distance $\beta T^{-n/m}.$ Then, for all $T>0$, there is a uniform bound on $|\mathcal{G}(T)|$ independent of ~$T>0$.
\end{lemma}
\begin{proof}
At each point $p \in \mathcal{G}(T)$, consider an $m$-dimensional Euclidean ball centered at $p$ with radius $\frac{\beta}{2}T^{-n/m}.$ Our hypothesis on the separation between points of $\mathcal{G}(T)$ implies that all $|\mathcal{G}(T)|$ balls are pairwise disjoint. Now, suppose that $(\alpha+\frac{\beta}{2})T^{-n/m}<\frac{1}{2}$ so that every ball in the argument is small enough to embed in $\mathbb{T}^m$ without wrapping around the torus. All of these disjoint balls can be contained in a large ball of radius $(\alpha+\frac{\beta}{2})T^{-n/m}$, so we have $$|\mathcal{G}(T)| \cdot V_m\left(\frac\beta2T^{-n/m}\right) \leq V_m\left(\left(\alpha+\frac{\beta}{2}\right)T^{-n/m}\right),$$ which means $$|\mathcal{G}(T)| \leq \left(\frac{2\alpha}{\beta}+1\right)^m,$$ which is a constant independent of $T$. Now, consider on the contrary that $(\alpha+\frac\beta2)T^{-n/m} \geq \frac{1}{2}.$ Assuming that $|\mathcal{G}(T)| \geq 2,$ we then have $\beta \leq 2\alpha$ since two points of the ball are at distance at most $2\alpha T^{-n/m}$. Then, we have that $\frac{\beta}{2}T^{-n/m} \leq \alpha T^{-n/m}.$ If $\frac{\beta}{2}T^{-n/m}<\frac{1}{2},$ then each ball of radius $\frac{\beta}{2}T^{-n/m}$ still embeds in $\mathbb{T}^m.$ Enclosing them in the torus $\mathbb{T}^m$ with volume $1$ yields $$|\mathcal{G}(T)| \cdot V_m\left(\frac{\beta}{2}T^{-n/m}\right) \leq \text{Vol}(\mathbb{T}^m)=1.$$ Rewriting our original assumption as $T^{-n/m}\geq \frac{1}{2\alpha+\beta}$, we have that $$|\mathcal{G}(T)| \cdot V_m(1)\left(\frac{\beta}{2(2\alpha+\beta)}\right)^m \leq 1,$$ so $|\mathcal{G}(T)|$ is bounded above by a constant independent of $T$: $$|\mathcal{G}(T)| \leq \frac{1}{V_m(1)}\left(\frac{4\alpha}{\beta}+2\right)^m.$$ If $\frac\beta2T^{-n/m}\geq \frac{1}{2},$ then we can  similarly set an upper bound of $\frac{1}{2}$ on the radii, which yields $$|\mathcal{G}(T)| \leq \frac{2^m}{V_m(1)},$$ which is also a constant independent of $T$. 
\end{proof}

\begin{proof}[Proof of Higher-Dimensional Boshernitzan-Dyson Theorem]

 By Lemma 3, every gap vector $\vec{\Delta}_j \in G(T)$ satisfies $$\|\vec{\Delta}_j\| \le S_{\max}(T)\leq \frac{C_2}{T^{n/m}}.$$ Additionally, by Lemma 1, each pair of gap vectors in $G(T)$ also has a minimum separation of $$S_{\text{min}}(T)\geq \frac{C_1}{T^{n/m}}.$$ Because we have satisfied the hypothesis of Lemma 4, it is evident that $|G(T)|$ is bounded by a constant independent of $T$.

\end{proof}

\section{Results on the Voronoi Cells Associated with $S_T(\vec L)$}
We will begin by providing a bound on the size of Voronoi cells. For a point $p \in S_T(\vec L)$, we define the Voronoi cell $\mathcal{V}(p)$ to be the set of all points $x$ on the $m$-dimensional torus $\mathbb{T}^m$ such that $\|x-p\| \leq \|x-q\|$ for all $q \in S_T(\vec L) \setminus \{p\}$, using the Euclidean $2$-norm.

\begin{lemma}
There exists a constant $A>0$ such that for all $T > 0$, for any $p \in S_T(\vec L)$, the Voronoi cell $\mathcal{V}(p)$ is contained within a Euclidean ball centered at $p$ with radius $AT^{-n/m}$.
\end{lemma}

\begin{proof}
    A proof analogous to the one provided in Lemma 3 confirms that there is a constant $C_2>0$ such that for any target vector $\vec{\alpha}$ on the torus, there exists $p \in S_T(\vec L)$ within distance $C_2 T^{-n/m}$. Thus, if $\|p-\alpha\|>C_2T^{-n/m},$ then $\alpha \not\in \mathcal{V}(p)$.

\end{proof}

\begin{definition}
Let $S \subseteq \mathbb{T}^m$ be a finite set. If $p \in S$, we say that the Voronoi cell $\mathcal{V}(p)$ is {determined by} $\{q_1, \dots, q_\ell\} \subseteq S$ if for any point $x \in \mathcal{V}(p)$, the closest point to $x$ from $S \setminus \{p\}$ is from $\{q_1, \dots, q_\ell\}$.
\end{definition}

\begin{lemma}
    For any constant $A>0$, there exists a constant $\mathcal{K} \in \mathbb{N}$ such that for all $T>0$, the set of vectors$$H(T)=\{\vv{pq}\pmod{\vec{1}} \mid p,q \in S_T(\vec L),\|p-q\| \le 2A T^{-n/m}\} $$satisfies $|H(T)|\le \mathcal{K}$.
\end{lemma}
\begin{proof}
    Suppose that $\vv{pq}, \vv{rs} \in H(T)$ and $\vv{pq} \neq \vv{rs}$. Now, we may express these as $\vv{pq} = \vec{L}(\vec{k}_q - \vec{k}_p)$ and $\vv{rs} = \vec{L}(\vec{k}_s - \vec{k}_r)$, where $|\vec{k}_r-\vec{k}_s|,|\vec{k}_p-\vec{k}_q|\le \rho T$ (see Section 1.2 for the definition of $\rho$). Now, we can express the length of their difference as $$\|\vv{pq}-\vv{rs}\|=\|\vec{L}(\vec{k}_s-\vec{k}_r)-\vec{L}(\vec{k}_q-\vec{k}_p)\|=\|\vec{L}(\vec{k}_s-\vec{k}_r-\vec{k}_q+\vec{k}_p)\|=\|\vec{L}(\vec{N})\|,$$ where we set $\vec{N}=\vec{k}_s-\vec{k}_r-\vec{k}_q+\vec{k}_p$ satisfying $|\vec{N}| \leq 2\rho T$. Because $\vec{L}$ is Badly Approximable, we have $$\|\vv{pq}-\vv{rs}\|=\|\vec{L}(\vec{N})\| \geq \frac{C_{BA}}{|\vec{N}|^{n/m}} \geq \frac{C_{BA}}{(2\rho T)^{n/m}} = \frac{C_3}{T^{n/m}},$$ where $C_3=\frac{C_{BA}}{(2\rho)^{n/m}}$.
    By Lemma 4, we see that $|H(T)|$ is bounded by a constant $\mathcal{K}$ independent of ~$T$.
\end{proof}
Now, we can establish that there are a bounded number of distinct Voronoi cell shapes:

\begin{proof}[Proof of Uniform Bound on Number of Voronoi Shapes]
    We know that the Voronoi cell $\mathcal{V}(p)$ for any point $p \in S_T(\vec L)$ is defined by $$\mathcal{V}(p)=\{ x \in \mathbb{T}^m \mid \|x-p\| \leq \|x-q\| \text{ for all } q \in S_T(\vec L)\}.$$ Due to Lemma $5$, we only need to consider points $q$ such that $\|p-q\| \leq 2AT^{-n/m}.$ In addition, Lemma 6 gives us a set $\{\vec{v}_1,\vec{v}_2,\cdots,\vec{v}_\ell\}$ of at most $\mathcal{K}$ vectors such that for any $p \in S_T(\vec L)$, $\mathcal{V}(p)$ is determined by $p+\vec{v}_{i_1}, \dots ,p+\vec{v}_{i_j}$ where $\vec{v}_{i_1},\dots,\vec{v}_{i_j} \in \{\vec{v}_1,\dots,\vec{v}_\ell\}$. Hence, the number of distinct Voronoi shapes, up to translation, is bounded by $B_{vor}=2^\mathcal{K}.$ 

\end{proof}

To conclude this section, we will make one final statement about the Voronoi cells of the points in $S_T(\vec L)$. 
\begin{definition}
    The aspect ratio $\mathcal{A}$ of a Voronoi cell is defined as the ratio $$\frac{R_{\text{circumscribed}}}{r_{\text{inscribed}}},$$ where $R_{\text{circumscribed}}$ is the radius of the smallest $m$-dimensional Euclidean ball that fully contains the cell, and $r_{\text{inscribed}}$ is the radius of the largest $m$-dimensional Euclidean ball that is fully contained within the cell.
\end{definition}
\begin{lemma}
    There is a uniform bound $B_{asp}>1$ such that for all $T>1$ and $p \in S_T(\vec L)$, the aspect ratio of $\mathcal{V}(p)$ is bounded by $B_{asp}$.
\end{lemma}
\begin{proof}
    From Lemma 5, the Voronoi cell is contained within an $m$-dimensional Euclidean ball of radius $AT^{-n/m}$ centered at $p$. Additionally, a proof completely analogous to that given in Lemma 1 gives that the minimum separation of any two points in $S_T(\vec L)$ is bounded below by $C_1T^{-n/m}.$ Thus, an $m$-dimensional Euclidean ball of radius $\frac{C_1}{2}T^{-n/m}$ centered at $p$ must be inscribed within the Voronoi cell. Therefore, the aspect ratio $\mathcal{A}$ satisfies $$\mathcal{A} \leq \frac{AT^{-n/m}}{\frac{C_1}{2}T^{-n/m}}=\frac{2A}{C_1}=B_{asp},$$ as desired.
\end{proof}

\section{Explicit Construction of Systems of Badly Approximable Linear Forms}
To demonstrate the main theorem, we provide an explicit construction of systems of Badly Approximable linear forms for the case $m=2$ and $n=2$. So, we desire systems of linear forms $\vec{L} = (L_1, L_2)$ in two variables $x_1, x_2$ where
$$L_1(x_1,x_2)=\alpha_{11}x_1+\alpha_{12}x_2$$ $$L_2(x_1,x_2)=\alpha_{21}x_1+\alpha_{22}x_2$$ such that $\vec{L}$ is Badly Approximable. Following the construction in Theorem 4B from Schmidt's book \cite{SCHMIDT}, we first require a real algebraic number field of degree $m + n = 4$. We select the polynomial 
$$f(x) = x^4+2x^3-4x^2-4x+2.$$ By the Eisenstein Criterion with $p=2$, this polynomial is irreducible over the rationals. Furthermore, its roots $\varphi_1, \varphi_2, \varphi_3, \varphi_4$ are all real (approximately $-2.8, -1.2, 0.4,$ and $1.6$) and compose a set of conjugate algebraic integers. Now, we define the forms $L_1$ and $L_2$ such that they satisfy Equation (4.6) of Schmidt:
\begin{align*}
L_1+\varphi_1 L_2&=-(\varphi_1^2 x_1 + \varphi_1^3 x_2) \\
L_1+\varphi_2 L_2&=-(\varphi_2^2 x_1 + \varphi_2^3 x_2).
\end{align*}
In matrix form, this system is:
$$\begin{pmatrix} 1&\varphi_1\\ 1&\varphi_2 \end{pmatrix}\begin{pmatrix} L_1 \\ L_2 \end{pmatrix}=\begin{pmatrix} -(\varphi_1^2 x_1 + \varphi_1^3 x_2)\\-(\varphi_2^2 x_1+\varphi_2^3 x_2) \end{pmatrix}.$$The coefficient matrix is a Vandermonde matrix with determinant $\varphi_2 - \varphi_1 \neq 0$. Solving this system via Cramer's Rule yields 
\begin{align*}
L_1&=(\varphi_1\varphi_2)x_1+(\varphi_1\varphi_2(\varphi_1+\varphi_2))x_2 \\
L_2&=-(\varphi_1+\varphi_2)x_1-(\varphi_1^2+\varphi_1\varphi_2+\varphi_2^2)x_2,
\end{align*}
and comparing coefficients allows us to derive 
\begin{align*}
\alpha_{11}&=\varphi_1 \varphi_2 &\approx 0.61 \\ 
\alpha_{12}&= \varphi_1 \varphi_2(\varphi_1 + \varphi_2) &\approx 1.21 \\
\alpha_{21}&= -(\varphi_1+\varphi_2) &\approx -1.98 \\
\alpha_{22}&= -(\varphi_1^2+\varphi_1 \varphi_2+\varphi_2^2) &\approx -3.30
\end{align*}
where we let $\varphi_1 \approx 0.386$ and $\varphi_2 \approx 1.593$. \\ \\
Because these roots belong to a real algebraic number field of degree $m+n=4$, Theorem 4B from Schmidt \cite{SCHMIDT} guarantees that this specific system of linear forms $\vec{L}$ is Badly Approximable. So, the points generated by $\vec{L}(\vec{x}) \pmod{\vec{1}}$ for $\vec{x} \in \mathbb{Z}^2$ will satisfy the conditions of the Uniform Bound on Number of Voronoi Shapes, which limits the number of distinct Voronoi cells on $\mathbb{T}^2$, up to translation.
\begin{figure}
    \centering
    \includegraphics[width=0.8\linewidth]{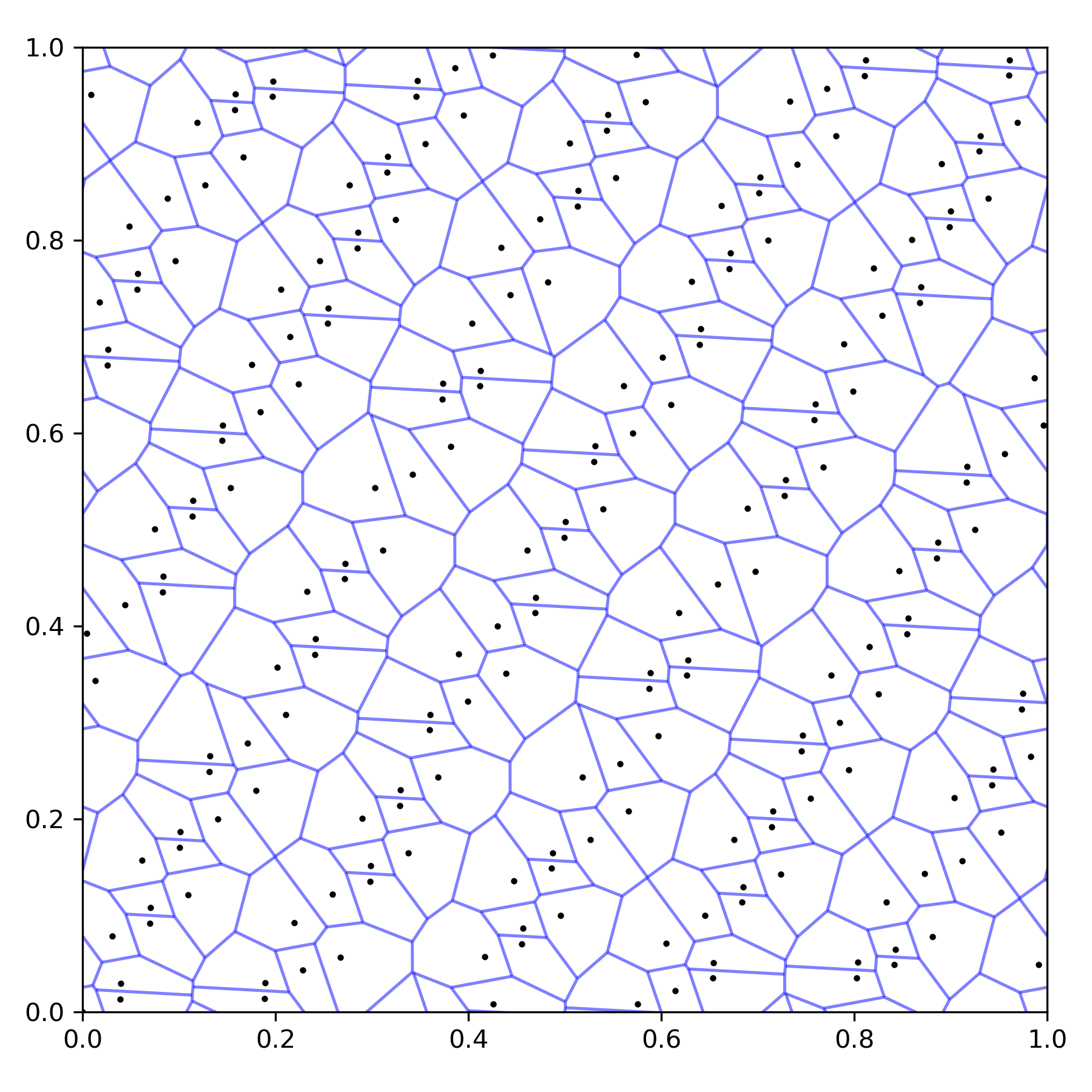}
    \caption{Voronoi Cells on $\mathbb{T}^2$ for $S_T(\vec L)$ and $(m,n)=(2,2)$.}
    \label{fig:placeholder}
\end{figure}

We provide Figure 1 of the Voronoi Cells on $\mathbb{T}^2$ for $S_T(\vec L)$ with $m=2$, $n=2$, $T=15$, and $\vec{L}$ being the linear form constructed earlier in this section. Here, the region $\mathcal{R}$ is $\mathcal{R}=\left[-\frac{1}{2},\frac{1}{2}\right]^2$, so the dilated set $T \cdot \mathcal{R}$ yields $|{x_1}|,|{x_2}|\leq \lfloor{\frac{T}{2}\rfloor}=7.$ This produces $225$ vectors in the figure. We remark that there seems to be a repetition of several shapes in the figure.

\section{Proof of the Higher-Dimensional Nearest-Neighbor Three Gap Theorem} 
We will use a strategy involving the space of lattices that we learned from Haynes and Marklof to prove the Higher-Dimensional Nearest-Neighbor Three Gap Theorem \cite{HM}. Throughout this section, unless otherwise specified, $|~|$ denotes the Euclidean norm on $\mathbb{R}^m$. Suppose $N \geq 2$. For convenience, let $N_+=N+\frac{1}{2}$. For $1 \leq n \le N$, let $\delta_{n,N}$ denote the distance from $n\vec\alpha\pmod{1}$ to its nearest neighbor within $S_N(\vec\alpha)$. One has: $$\delta_{n,N}=\min\{|(j-n)\vec\alpha+\vec\ell|:1 \leq j \le N, \vec\ell \in \mathbb{Z}^m,~ (j-n)\vec\alpha+\vec\ell \ne\vec0\}.$$ Here, the index $j=n$ is allowed when $\vec\ell \ne \vec0$. Define \begin{equation}M_{N_+,\vec\alpha}=\begin{pmatrix} N_+^{-1} & N_+^{1/m}\alpha_1  & \cdots & N_+^{1/m}\alpha_m \\
0 & N_+^{1/m} & & 0 \\ \vdots & & \ddots & \\ 0 & 0 & & N_+^{1/m} \end{pmatrix}.\end{equation} Since $\det(M_{N_+,\vec\alpha})=N_+^{-1}(N_+^{1/m})^m=1,$ we have $M_{N_+,\vec\alpha}\in\text{SL}(m+1,\mathbb{R}).$ The lattice $\Lambda=\mathbb{Z}^{m+1}M_{N_+,\vec\alpha}$ consists of vectors of the form $$(u,\vec v)=\left(\frac{q}{N_+},N_+^{1/m}(q\vec\alpha+\vec{p})\right)$$ where $q \in \mathbb{Z}$ and $\vec{p} \in \mathbb{Z}^m$ (where we interpret $(q,\vec p) \in \mathbb{Z}^{m+1}$ as a row vector). 
For any $M \in \text{SL}(m+1,\mathbb{R}),$ consider the lattice $\Lambda m =\mathbb{Z}^{m+1} M$ and define $$F(M,t)=\min\{|\vec{v}|:(u,\vec{v}) \in \Lambda, -t<u<1-t, \vec{v}\neq \vec{0}\}$$ where $0<t<1.$ The admissible set is non-empty and its minimum is obtained and positive, as shown in Proposition 1 of \cite{HM}. We call $\vec{v}$ the \textit{tranverse component} of a lattice vector $(u,\vec{v})$. Given $t \in (0,1),$ a lattice vector $(u,\vec{v})$ is \textit{admissible} at time $t$ if $-t<u<1-t$ and $\vec{v} \neq \vec{0}$. We also say such a lattice vector $(u,\vec{v})$ is \textit{active} at time $t$ if $-t<u<1-t,~v \neq 0$, and $|\vec{v}|=F(M,t)$. Let $\mathcal{F}(M)$ denote the set of all possible values of $F(M,t)$ for $t \in (0,1)$. Returning to our specific choice of $M_{N_+,\vec\alpha}$ given in $(1)$, Haynes and Marklof proved for any $N \geq 2$ and any $1 \le n \le N$ that $$\delta_{n,N}=N_+^{-1/m}F\left(M_{N_+,\vec\alpha},\frac{n}{N_+}\right).$$

We now return to arbitrary $M \in \text{SL}(m+1,\mathbb{R}).$ Let
$R=\max_{0<t<1}F(M,t).$  For each $0<r\leq R,$ let $D_r(M)$ denote the set of projective directions of vectors $\vec{v}$ of length $r$ such that $(u,\vec{v})$ is active at some time $t$. For arbitrary $0<s\leq R$, let $$D_{<s}(M)=\{(r,\vec{l}) \mid 0<r<s,~ r \in \mathcal{F}(M),~\vec l \in D_r(M)\}.$$  We analogously define $D_{\leq s}(M)$. In particular, $r$ denotes the length $\vec{v}$ of the active vector $(u,\vec{v}),$ and $\vec{l}$ denotes the projective direction of $\vec{v}$. Then, the Higher-Dimensional Nearest-Neighbor Three Gap Vector Theorem is an immediate corollary to the following:
\begin{theorem}
    For any $M \in \text{SL}(m+1,\mathbb{R})$, define $R=\text{max}_{0<t<1}{F}(M,t).$ We have $\#D_{\leq R}(M) \leq 2 \cdot 3^m.$
\end{theorem}
We will now prove several statements that will be used in the proof of Theorem 1.
\begin{lemma}[Reflection Symmetry]
    For every $0<t<1,$ we have $$F(M,t)=F(M,1-t).$$ More specifically, if a lattice vector $(u,\vec{v})$ is active at time $t$, then $(-u,-\vec{v})$ is active at time $1-t$.
\end{lemma}
\begin{proof}
    Recall that a lattice vector $(u,\vec{v})$ is admissible at time $t$ if $-t<u<1-t$ and $\vec{v} \neq \vec0$. Multiplying all of these terms by $-1$, the direction of the inequality reverses, yielding $-(1-t)<-u<t.$ But note that $1-(1-t)=t,$ so $$-(1-t)<-u<1-(1-t),$$ which corresponds to the condition on $u$ in order for $(-u,-\vec{v})$ to be admissible at time $1-t$. Furthermore, since $\Lambda$ is a lattice, if $(u,\vec{v}) \in \Lambda,$ then $(-u,-\vec{v}) \in \Lambda.$ 
    
    So, there is a bijection from the elements of admissible vectors at time $t$ to the admissible vectors at time $1-t$. This is clear as for every admissible vector $(u,\vec{v})$ at time $t$,  $(-u,-\vec{v})$ is an admissible vector at time $1-t$. Observe that $|-\vec{v}|=|\vec{v}|$ for all such pairs of vectors. Therefore, $$F(M,t)=F(M,1-t).$$ Moreover, if $(u,\vec{v})$ attains the minimum length at time $t$, then $(-u,-\vec{v})$ must attain the minimum length at time $1-t$.
\end{proof}

\begin{lemma}
    Suppose there exists a lattice vector $(u,\vec{v}) \in \Lambda$ satisfying $|u|<\frac{1}{2}$ and $\vec{v} \neq \vec0.$ Then, for every $0<t<1$, we have $F(M,t) \leq |\vec{v}|.$
\end{lemma}
\begin{proof}
    First, consider when $0 \leq u<\frac{1}{2}.$ We show that for all $0<t<1,$ either $(u,\vec{v})$ or $(-u,-\vec{v})$ is admissible for each $0<t<1$. Given a vector $(u,\vec{v})$, it is admissible when $$-t<u<1-t.$$ Since $t>0$ and $u \geq 0,$ we see $$-t < 0 \leq u,$$ so $-t<u$ is guaranteed. Now, if $u<1-t,$ then we require $t<1-u.$ Therefore, $(u,\vec{v})$ is admissible at all times $0<t<1-u.$ 

    We now consider the vector $(-u,-\vec{v}),$ which is admissible when $-t<-u<1-t.$ From $-t<-u,$ we have $t>u.$ From $-u<1-t,$ we have $t<1+u.$ But $u \geq 0$, so this is equivalent to $t<1$. So this vector is admissible for all $u<t<1.$
    
    Since $u<\frac{1}{2},$ we see $u<1-u.$ Therefore, the union of the intervals $(0,1-u)$ and $(u,1)$ is $(0,1).$ So, for any $0<t<1,$ at least one of the vectors $(u,\vec{v})$ or $(-u,-\vec{v})$ is admissible. If we instead had $-\frac{1}{2}<u<0,$ we can replace $(u,\vec{v})$ with $(-u,-\vec{v})$ which satisfies $0<-u<\frac{1}{2}$ and apply the same argument above. So, we have $F(M,t) \leq |\vec{v}|$ for all $0<t<1$ since $(u,\vec{v})$ or $(-u,-\vec{v})$ is admissible everywhere.
\end{proof}

\begin{corollary}
    Suppose $(u,\vec{v})$ is active at some $0<t<1$ and $$|\vec{v}|<\max_{0<t<1}F(M,t).$$ Replacing $(u,\vec{v})$ with $(-u,-\vec{v})$ if necessary, we have $\frac{1}{2} \leq u <1.$
\end{corollary}
\begin{proof}
    Given that $(u,\vec{v})$ must be active at some time $0<t<1$, we have $-t<u<1-t.$ Then, it is clear that $$-1<-t<u<1-t<1,$$ so $-1<u<1.$ So if $u<0,$ we can replace the vector $(u,\vec{v})$ with $(-u,-\vec{v})$ which is also active at time $1-t$ from reflection symmetry. This means we can assume $0 \leq u<1.$ 

    Therefore, we may apply Lemma 9 to $(u,\vec{v})$, so if $u <\frac{1}{2},$ we have a contradiction with our assumption that $|\vec{v}|<\max_{0<t<1}F(M,t).$ So, $u \geq \frac{1}{2},$ and combined  with $u<1,$ we have $$\frac{1}{2} \leq u<1.$$
\end{proof}

We will now count all non-maximal types of vectors. 

\begin{proposition}
    We have
    $\#D_{<R}(M)\leq 3^m.$
\end{proposition}

\begin{proof}
    For a pair $(r_i,\vec{l_i}) \in D_{<R}(M)$, choose an active vector $(u_i,\vec{v_i})$ such that $|\vec{v_i}|=r$ and $[\vec{v_i}]=\vec{l},$ where $[\vec{v_i}]$ denotes the projective direction of $\vec{v_i}$. 

    From Corollary $1$, we can choose the sign of $u$ such that $\frac{1}{2} \leq u<1.$ We now consider another distinct $(r_j,\vec{l_j}) \in D_{<R}(M)$ and define $(u_j,\vec{v_j})$ in the same way as above. Then, because $u_i,u_j \in \left[\frac{1}{2},1\right),$ we see $$-\frac{1}{2}<u_i-u_j<\frac{1}{2},$$ or $|u_i-u_j|<\frac{1}{2}.$ Because $\Lambda$ is additive, it is clear that $$(u_i,\vec{v_i})-(u_j,\vec{v_j})=(u_i-u_j,\vec{v_i}-\vec{v_j}) \in \Lambda.$$  Since $|u_i-u_j|<\frac{1}{2}$ and $\vec{v_i} \neq \vec{v_j}$, Lemma 9 tells us $|\vec{v_i}-\vec{v_j}|\geq R$. Because all such $(r,\vec{l})$ represent non-maximal vectors, we know $0<|\vec{v_i}|,|\vec{v_j}|<R.$ So, it is sufficient to determine an upper bound on the number of points that can lie within an open $m$-dimensional Euclidean ball of radius $R$ such that each pair of points are at least a distance $R$ apart. Let $B\left(\vec{v_i},\frac{R}{2}\right)$ represent a ball of radius $\frac{R}{2}$ centered at $\vec{v_i}.$ Because $$|\vec{v_i}-\vec{v_j}| \geq R$$ for each choice of distinct $i$ and $j$, the interiors of all of these balls are disjoint. Furthermore, all of these balls can be contained within a ball of radius $\frac{R}{2}+R=\frac{3R}{2}.$ So, if there are $\#D_{<R}(M)$ non-maximal types of tranverse vectors, comparing the volumes of these regions yields $$\#D_{<R}(M)~\text{vol}\left(B_m\left(\frac{R}{2}\right)\right) \leq \text{vol}\left(B\left(\frac{3R}{2}\right)\right)$$ where $B_m(r)$ denotes the volume of a $m$-dimensional ball with radius $r$. Because the volume of these balls scale as a $m$-th power of the radius, we observe $$3^m\text{vol}\left(B_m\left(\frac{R}{2}\right)\right)=\text{vol}\left(B_m\left(\frac{3R}{2}\right)\right),$$ 
    so $$\#D_{<R}(M) \leq 3^m.$$
\end{proof}

We will now analyze tranverse vectors who have length $|\vec{v}|=R.$

\begin{proposition}
    We have $\#D_R(M) \leq 3^m.$
\end{proposition}
\begin{proof}
    Choose an active vector $(u_i,\vec{v_i})$ for each projective direction in $D_R(M)$. By reflection symmetry, we can choose each vector $(u_i,\vec{v_i})$ such that $0 \leq u_i<1$ for each pair. 

    Now, consider any two distinct vectors $(u_i,\vec{v_i})$ and $(u_j,\vec{v_j})$ and without loss of generality, suppose $u_i \geq u_j.$ Since $(u_i,\vec{v_i})$ is active, there exists some time $0<t_i<1$ for which $$-t_i<u_i<1-t_i, \quad |\vec{v_i}|=F(M,t_i)=R.$$ We now consider the difference $(u_i-u_j,\vec{v_i}-\vec{v_j}) \in \Lambda.$ We will show this vector is admissible at time $t_i$. Since $u_i \geq u_j,$ we know $u_i-u_j \geq 0.$ Since $0<t_i,$ it is clear that $-t_i<0,$ so $$-t_i<0<u_i-u_j.$$ Now, since $u_j \geq 0$ and because $u_i$ is active at time $t_i$, we see $u_i-u_j \leq u_i<1-t_i$. Finally, we have $$-t_i<u_i-u_j<1-t_i.$$ However, if $\vec{v_i}=\vec{v_j},$ then they must determine the same projective direction, which contradicts our assumption that $(u_i,\vec{v_i})$ and $(u_j,\vec{v_j})$ represented distinct elements of $D_R(M).$ Hence, $\vec{v_i} \neq \vec{v_j}$ and $(u_i-u_j,\vec{v_i}-\vec{v_j})$ is admissible at time $t_i$. Because $R$ is the minimum length of admissible vectors at time $t_i$, we have $$|\vec{v_i}-\vec{v_j}| \geq F(M,t_i)= R.$$  By a volume argument analogous to the one given in the upper bound of non-maximal tranverse vectors, we see $$\#D_R(M) \leq 3^m.$$ 
\end{proof}

\begin{proof}[Proof of Higher-Dimensional Nearest-Neighbor Three Gap Vector Theorem]
    We first show every projective nearest neighbor vector corresponds to an active transverse vector $\vec{v}$ of length $|\vec{v}| \leq R$. To see this, consider a gap vector starting at $n\vec\alpha$ and let $j\vec\alpha$ be one of its nearest neighbors. Choose $\vec\ell$ such that $$\vec w=(j-n)\vec\alpha+\vec\ell$$ is the shortest representative of this gap. By the definition of the lattice $\Lambda$, we have that $$(u,\vec v)=
    \left(\frac{j-n}{N_+},N_+^{1/m}\vec w\right)$$ belongs to $\Lambda$. Furthermore, since $1 \leq j \le N$, this vector is admissible at time $t=\frac{n}{N_+}$. We finally obtain $$|\vec v|=N_+^{1/m}|\vec w|=N_+^{1/m}\delta_{n,N}=F\left(M_{N_+,\vec\alpha},\frac{n}{N_+}\right),$$ which means $\vec v$ is active.
    
    If $|\vec{v}|<R$, the type belongs to $D_{<R}(M)$, which contains at most $3^m$ elements by Proposition 1.
    If $|\vec{v}|=R$, its projective direction belongs to $D_R(M)$, which also contains at most $3^m$ elements by Proposition 2. Thus, there are at most $2 \cdot 3^m$ types of undirected nearest neighbor vectors.
    Finally, whenever a projective vector $\vec{v}$ occurs, the vector $-\vec{v}$ may also occur. Therefore, every type of projective nearest neighbor vector corresponds to at most $2$ nearest-neighbor vectors.
\end{proof}

\begin{remark}
    When $m=2$, Euclidean geometry gives $\#D_{<R}(M)\le 5$ and $\#D_R(M)\leq 5$. Hence, we obtain the bound $2\cdot(5+5)=20$ in place of $4\cdot3^2=36$.
\end{remark}

\bibliographystyle{plain}
\bibliography{references2}

\end{document}